\documentclass[a4paper]{amsart}
\usepackage{a4wide}
\usepackage{amsmath}
\usepackage{amsthm}
\usepackage{amsfonts}
\usepackage{amssymb}
\usepackage{mathrsfs}
\usepackage{tikz}
\usetikzlibrary{calc}
\usepackage[hidelinks]{hyperref}
\usepackage{graphicx}
\usepackage{enumitem}

\theoremstyle{plain}
\newtheorem*{theorem*}{Theorem}
\newtheorem*{problem*}{Problem}
\newtheorem*{proposition*}{Proposition}

\theoremstyle{remark}

\def \bn {\mathbf n}
\def \RR {\mathbb R}
\def \cA {\mathcal A}

\title[Coxeter arrangement]{Characterizations of Coxeter arrangements}
\author{Hao Chen}
\address{ShanghaiTech University, Pudong, Shanghai, China}
\email{chenhao5@shanghaitech.edu.cn}
\author{Erxiao Wang}
\address{Zhejiang Normal University, Jinhua, China}
\email{wang.eric@zjnu.edu.cn}
\thanks{
	Chen was supported by the National Science Foundation under Grant No.\
	DMS-1440140 while the author was in residence at the Mathematical Sciences
	Research Institute in Berkeley, California, during the Fall 2017 semester and
	by ShanghaiTech University under AI Initiative (AI2026B16).  Wang was
	supported by National Natural Science Foundation of China NSFC-RGC
	12361161603.
}


\begin{document}

\begin{abstract}
	Let $\cA$ be a finite arrangement of linear hyperplanes.  We prove that $\cA$
	is a Coxeter arrangement if all the regions of $\cA$ are isometric, or if all
	the regions are cones with the same solid angle.  These provide
	characterizations for Coxeter arrangements.

	This paper is the result of digesting an AI-generated proof.
\end{abstract}

\maketitle

A finite \emph{real hyperplane arrangement}, or simply an \emph{arrangement},
is a set $\cA$ of hyperplanes in $\RR^d$.  We say that $\cA$ is \emph{central}
if all the hyperplanes are linear, i.e.\ they all pass through the origin.  We
say that $\cA$ is \emph{essential} if the normal vectors of the hyperplanes in
$\cA$ span $\RR^d$.  For an essential central arrangement, the origin is the
only intersection of all the hyperplanes in $\cA$.  Any non-essential central
arrangement $\cA$ gives rise to an essential central arrangement by projecting
$\cA$ onto the orthogonal complement of the intersection of all hyperplanes in
$\cA$.

The \emph{regions} of $\cA$ are the connected components of $\RR^d \setminus
\cA$.  Two regions are \emph{adjacent} if the intersection of their boundaries
has codimension $1$.  The intersection is termed a \emph{wall} and must belong
to a hyperplane.  We say that $\cA$ is \emph{isometric} if all its regions are
isometric.  An isometric arrangement must be central up to a translation, so
that all its regions are unbounded cones, and its intersection with the unit
sphere gives a monohedral tiling.

We refer the readers to~\cite{orlik1992} for general reference on hyperplane
arrangements.

We use $s_H$ to denote the reflection in a hyperplane $H$.  An arrangement
$\cA$ is a \emph{Coxeter arrangement} or \emph{reflection arrangement} if $\cA$
is invariant under the reflections $s_H$ with $H \in \cA$.  If this is the
case, then $\cA$ must be central up to a translation, and the group generated
by $\{ s_H | H \in \cA \}$ is a finite reflection group (abstractly a Coxeter
group).  Its action on the set of regions is transitive.  Hence Coxeter
arrangements must be isometric.  We refer the readers to~\cite{humphreys1990}
for general reference on reflection groups and Coxeter groups.

The following question was asked in~\cite[Problem 13]{klivans2011}
\begin{problem*}
	Is there an isometric real central hyperplane arrangement that is not a
	Coxeter arrangement?
\end{problem*}

It was proved in~\cite{ehrenborg2016} that no such arrangement exists in
$\RR^3$.  In other words, any isometric real central hyperplane arrangement in
$\RR^3$ is a Coxeter arrangement.  This characterizes three-dimensional Coxeter
arrangements.

Our main result is a stronger characterization for all dimensions.

\begin{theorem*}
	Let $\cA$ be an essential central arrangement.  Then the followings are
	equivalent:
	\begin{enumerate}[label=(\roman*)]
		\item $\cA$ is Coxeter.
		\item $\cA$ is isometric.
		\item All regions of $\cA$ are cones with the same solid angle.
		\item For any pair of adjacent regions $R$ and $R'$ bounded by the same
			hyperplane $H \in \cA$, it is \emph{not} true that $s_H R \subsetneq R'$.
		\item All rank-two subarrangements of $\cA$ are Coxeter. 
	\end{enumerate}
\end{theorem*}

Here, a rank-two subarrangement of $\cA$ is an arrangement $\cA'$ consisting of
all hyperplanes in $\cA$ that contains a codimension-two subspace $U$.  The
implications (i) $\Rightarrow$ (ii), (ii) $\Rightarrow$ (iii), and (iii)
$\Rightarrow$ (iv) are trivial.  The implication (v) $\Rightarrow$ (i) was
proved in~\cite{ehrenborg2016}.

We only need to prove the implication (iv) $\Rightarrow$ (v).  Note that a
rank-two subarrangement is Coxeter if and only if the dihedral angles around
the codimension-two subspace are all equal.  So we only prove the following
proposition, which is the contrapositive for the implication (iv) $\Rightarrow$
(v).

\begin{proposition*}
	Let $\cA$ be an essential central arrangement.  If two adjacent dihedral
	angles in some rank-two subarrangement $\cA'$ of $\cA$ are not equal, let $H
	\in \cA' \subset \cA$ be their common bounding hyperplane, then there exists
	a pair of adjacent regions $R_+$ and $R_-$ bounded by $H$ such that $s_H R_-
	\subsetneq R_+$.
\end{proposition*}

\begin{proof}
	Without loss of generality, we may assume that $H \in \cA$ is the
	hyperplane $x_0 = 0$.  The restriction of $\cA$ to $H$ is the set
	\[
		\cA_0 = \{ K \cap H \mid K \in \cA, K \ne H\}.
	\]
	This is a central essential arrangement in $H$.

	On the other hand, we visualize the hyperplane arrangement $\cA$ in the
	projective space $\RR \mathrm{P}^{d-1}$.  We can use either of the two affine
	hyperplanes $H_\pm$ defined by $x_0 = \pm 1$ as a chart.  On each affine
	hyperplane, we obtain a hyperplane arrangement
	\[
		\cA_\pm = \{ K \cap H_\pm \mid K \in \cA, K \ne H \}.
	\]
	This is an arrangement in $H_\pm$, but not central.  In particular, if $K
	\cap H = K' \cap H$, then $K \cap H_\pm$ and $K' \cap H_\pm$ appear as a pair
	of parallel affine hyperplanes in $H_\pm$.

	We have obtained three arrangements in $\RR^{d-1}$, and they are closely
	related.  Regions of $\cA_0$, representing the regions of $\cA$ bounded by
	$H$, correspond to unbounded regions of $\cA_\pm$ whose recession cones have
	non-empty interiors.  A maximal set of parallel affine hyperplanes in
	$\cA_\pm$, representing a rank-two subarrangement of $\cA$, corresponds to a
	linear hyperplane in $\cA_0$.  Let $N$ be the set of unit normal vectors of
	hyperplanes in $\cA_0$ up to sign ($\bn$ and $-\bn$ do not both appear in
	$N$).  Then a hyperplane in $\cA_+$ is of the form
	\[
		\langle\bn, x\rangle = b, \quad \bn \in N, \quad b \in \RR,
	\]
	and the corresponding hyperplane in $\cA_-$ is given by $\langle\bn, x
	\rangle = -b$.  Let $B_\bn$ be the set of $b \in \RR$ such that
	$\langle \bn, x \rangle = b$ is a hyperplane in $\cA_+$.  We define
	\[
		m_\bn = \min\{b \in B_\bn\},\quad
		M_\bn = \max\{b \in B_\bn\},\quad
  	c_\bn = \frac{M_\bn + m_\bn}{2},\quad
   	h_\bn = \frac{M_\bn - m_\bn}{2}.
  \]
  We may assume that $c_\bn \ge 0$ for all $\bn \in N$.  If this
  is not the case for some $\bn$, we may replace it by $-\bn$.

  Note that $|b|$ is cotangent of the non-obtuse dihedral angle between $K$ and
  $H$.  So $c_\bn = 0$ ($M_\bn = -m_\bn$) indicates that adjacent dihedral
  angles are equal.  The hypothesis of the proposition assumes the opposite.
  In the following, we assume some $c_\bn \ne 0$ and find a region $T$ of
  $\cA_0$ that bounds two regions $R_+$ and $R_-$ of $\cA$ satisfying the
  conclusion of the proposition.

  Let $N_+ = \{\bn \in N \mid c_\bn > 0\}$.  We order $N_+$ as a sequence
  $(\bn_1, \bn_2, \dots, \bn_m)$ in \emph{non-increasing order} of $M_\bn$, and
  write $m_i, M_i, c_i, h_i$ correspondingly.  We construct a cone in $H$
  iteratively in $m$ steps as follows: Start with $U_0 = H$ and a set of index
  $J_0 = \emptyset$.  At step $i$ ($1 \le i \le m$), if some $x \in U_{i-1}$ is
  on the negative side of $\bn_i$ ($\langle \bn_i, x \rangle < 0$), we set $U_i
  = \{x \in U_{i-1} | \langle \bn_i, x \rangle < 0\}$, and $J_i = J_{i-1} \cup
  \{i\}$.  Otherwise, $U_{i-1}$ (being open) is on the positive side of $\bn_i$
  and we set $U_i=U_{i-1}$ and $J_i = J_{i-1}$.  After $m$ steps, the cone $U =
  U_m$ is given by
  \[
		U = \{x \in H \mid \langle \bn_j, x \rangle < 0, \forall j \in J\}.
  \]
  We pick a region $T$ of $\cA_0$ within this cone that is bounded by $\langle
  \bn_k, x \rangle = 0$ for some $k \in J$.  This can be done by taking a point
  $x$ on the facet of $U$ with $\langle \bn_k, x \rangle = 0$ while avoiding
  all other hyperplanes of $\cA_0$, move $x$ slightly into $U$, and take $T$ to
  be the region of $\cA_0$ that $x$ lies in.  The corresponding unbounded
  regions $T_\pm$ in $\cA_\pm$ are
	\begin{align*}
		T_+ &= \Big\{x \in H \mid \langle \bn, x \rangle \begin{cases}
				> M_\bn,& \text{if $T$ is on the positive side of $\bn$},\\
				< m_\bn,& \text{if $T$ is on the negative side of $\bn$}
		\end{cases}\Big\},
		\\
		T_- &= \Big\{x \in H \mid \langle \bn, x \rangle \begin{cases}
				> -m_\bn,& \text{if $T$ is on the positive side of $\bn$},\\
				< -M_\bn,& \text{if $T$ is on the negative side of $\bn$}
		\end{cases}\Big\}.
	\end{align*}

	Now consider an $x$ satisfying all the inequalities of $T_-$	
	\begin{itemize}
		\item If $c_\bn = 0$, we have $m_\bn = - M_\bn$, so the corresponding
			inequalities for $T_\pm$ are the same.

		\item If $\bn = \bn_j \in N_+$ with	$j \in J$, $T$ is on the negative side
			of $\bn_j$.  We have $\langle \bn_j, x \rangle < - M_j < m_j$,
			so $x$ satisfy the corresponding inequality for $T_+$.

		\item If $\bn = \bn_i \in N_+$ with $i \not\in J$, $T$ is on the positive
			side of $\bn_i$.  Let $y = x - M_i \bn_i$.  For any $j \in J$ with $j <
			i$, we have $\langle \bn_j, y\rangle < - M_j + M_i \le 0$ (because of the
			ordering).  So $y$ is on the negative side of every $\bn_j$ with $j \in
			J$ and $j < i$.  It is then in $U_i$ which, by construction, is on the
			positive side of $\bn_i$.  Consequently, we conclude that $\langle \bn_i,
			x \rangle > M_i$, satisfying the inequality for $T_+$.
	\end{itemize}
  We have checked all the inequalities of $T_+$, proving that $T_- \subseteq
  T_+$.

	Remember that $T$ was picked with a facet in the hyperplane $\langle \bn_k, x
	\rangle = 0$ for some $k \in J$. Pick $x$ in the relative interior of this
	facet and write $y = K x - h_k \bn_k$.  Then
	\[
		m_k > \langle \bn_k, y \rangle = - h_k > -M_k.
	\]
	So $y$ satisfies the corresponding inequality for $T_+$ but not the inequality
	for $T_-$.  Moreover, for sufficiently large $K$, $y$ belongs to $T_+$.  This
	proves that $T_- \subsetneq T_+$.

	The charts $H_\pm$ are symmetric with respect to $H$.  So the regions $R_+$
	and $R_-$ in $\cA$ corresponding to $T_+$ and $T_-$ are adjacent and both
	bounded by $T \subset H$.  The fact that $T_- \subsetneq T_+$ then implies
	that $s_H R_- \subsetneq R_+$.
\end{proof}

\subsection*{Acknowledgement}

The first author thanks Caroline Klivans for sharing this problem while the
author was in residence at the Mathematical Sciences Research Institute in
Berkeley, California, during the Fall 2017 semester.  A draft for dimension $4$
was produced at the time but the proof was not complete.

A proof for all dimensions was obtained by the second author with the
assistance of ChatGPT 6.3 Astra.  The authors carefully checked and digested
the proof before preparing the current short note.  The original output of
ChatGPT is included as a separate PDF for reference in the arXiv submission of
this note.

\bibliographystyle{alpha}
\bibliography{References}

\end{document}